\documentclass[leqno,10pt]{amsart}

\PassOptionsToPackage{dvipsnames}{xcolor}

\usepackage[utf8]{inputenc}
\usepackage[english]{babel}
\usepackage{epigraph}
\usepackage{microtype}
\usepackage{mathtools}  
\usepackage{amssymb, amsthm, mathrsfs}
\usepackage{braket}     
\usepackage{esint}      
\usepackage{xfrac, nicefrac}

\usepackage{graphicx}
\usepackage{color}

\usepackage{enumitem}   
\usepackage[toc]{appendix}
\usepackage{csquotes}   
\usepackage[colorlinks, pdfpagelabels, pdfstartview=FitH, bookmarksopen=true, bookmarksnumbered = true, linkcolor = NavyBlue, plainpages = false, hypertexnames = false, citecolor = OliveGreen] {hyperref}   
\usepackage{orcidlink} 

\usepackage[a4paper, margin=2.5cm]{geometry}
\allowdisplaybreaks

\numberwithin{equation}{section}

\newcommand{\R}{\mathbb{R}} \newcommand{\N}{\mathbb{N}} 
\newcommand{\dx}{\,dx}

\newcommand{\x}{\textnormal{\texttt{x}}}

\DeclareMathOperator{\divergence}{div}
\DeclareMathOperator*{\osc}{osc}

\def\mean#1{\mathchoice%
          {\mathop{\kern 0.2em\vrule width 0.6em height 0.69678ex depth -0.58065ex
                  \kern -0.8em \intop}\nolimits_{\kern -0.4em#1}}%
          {\mathop{\kern 0.1em\vrule width 0.5em height 0.69678ex depth -0.60387ex
                  \kern -0.6em \intop}\nolimits_{#1}}%
          {\mathop{\kern 0.1em\vrule width 0.5em height 0.69678ex
              depth -0.60387ex
                  \kern -0.6em \intop}\nolimits_{#1}}%
          {\mathop{\kern 0.1em\vrule width 0.5em height 0.69678ex depth -0.60387ex
                  \kern -0.6em \intop}\nolimits_{#1}}}
                  
\newcommand{\aveint}[2]{\mathchoice
  {\mathop{\kern 0.2em\vrule width 0.6em height 0.7ex depth -0.6ex \kern -0.8em \intop}\nolimits_{\kern -0.45em#1}^{#2}}
  {\mathop{\kern 0.1em\vrule width 0.5em height 0.7ex depth -0.6ex \kern -0.6em \intop}\nolimits_{#1}^{#2}}
  {\mathop{\kern 0.1em\vrule width 0.5em height 0.7ex depth -0.6ex \kern -0.6em \intop}\nolimits_{#1}^{#2}}
  {\mathop{\kern 0.1em\vrule width 0.5em height 0.7ex depth -0.6ex \kern -0.6em \intop}\nolimits_{#1}^{#2}}}

\makeatletter
\DeclareFontFamily{OMX}{MnSymbolE}{}
\DeclareSymbolFont{MnLargeSymbols}{OMX}{MnSymbolE}{m}{n}
\SetSymbolFont{MnLargeSymbols}{bold}{OMX}{MnSymbolE}{b}{n}
\DeclareFontShape{OMX}{MnSymbolE}{m}{n}{
    <-6>  MnSymbolE5
   <6-7>  MnSymbolE6
   <7-8>  MnSymbolE7
   <8-9>  MnSymbolE8
   <9-10> MnSymbolE9
  <10-12> MnSymbolE10
  <12->   MnSymbolE12
}{}
\DeclareFontShape{OMX}{MnSymbolE}{b}{n}{
    <-6>  MnSymbolE-Bold5
   <6-7>  MnSymbolE-Bold6
   <7-8>  MnSymbolE-Bold7
   <8-9>  MnSymbolE-Bold8
   <9-10> MnSymbolE-Bold9
  <10-12> MnSymbolE-Bold10
  <12->   MnSymbolE-Bold12
}{}

\let\llangle\@undefined
\let\rrangle\@undefined
\DeclareMathDelimiter{\llangle}{\mathopen}%
                     {MnLargeSymbols}{'164}{MnLargeSymbols}{'164}
\DeclareMathDelimiter{\rrangle}{\mathclose}%
                     {MnLargeSymbols}{'171}{MnLargeSymbols}{'171}
\makeatother

\newcommand{\linethrough}{\mathpalette\@thickbar}
\makeatletter
\newcommand{\@thickbar}[2]{{#1\mkern0mu\vbox{
  \sbox\z@{$#1#2\mkern-0.5mu$}%
  \dimen@=\dimexpr\ht\tw@-\ht\z@+2\p@\relax
  \hrule\@height0.5\p@
  \vskip\dimen@ \box\z@}}}
\makeatother

\makeatletter
\newcommand{\pushright}[1]{\ifmeasuring@#1\else\omit\hfill$\displaystyle#1$\fi\ignorespaces}
\newcommand{\pushleft}[1]{\ifmeasuring@#1\else\omit$\displaystyle#1$\hfill\fi\ignorespaces}
\makeatother

\newtheorem{theorem}{Theorem}[section]
\newtheorem*{theorem*}{Theorem}
\newtheorem{lemma}[theorem]{Lemma}
\newtheorem{proposition}[theorem]{Proposition}
\newtheorem*{proposition*}{Proposition}

\newtheorem{remark}[theorem]{Remark}
\newtheorem*{remark*}{Remark}

\title[Sharp H\"older estimates for $p$-Laplace type equations with measure data]{Sharp H\"older estimates for $p$-Laplace type equations\\ with measure data}

\author[Baroni]{Paolo Baroni \orcidlink{0000-0002-2683-4025}}
\address{Paolo Baroni \\ Dipartimento di Scienze Matematiche, Fisiche e Informatiche, Universit\`a di Parma, Parco Area delle Scienze, 53/A, 43124 Parma, Italy\\ ORCID ID: 0000-0002-2683-4025}
\email{\url{paolo.baroni@unipr.it}}

\date{}

\begin{document}

\begin{abstract}
We show that local energy solutions of scalar equations of $p$-Laplacian type, with measurable coefficients and signed Radon measure data, are locally H\"older continuous for $p>n\geq2$, with the same exponent as the fundamental solution of the $p$-Laplacian; this exponent is therefore optimal. We also show that the gradient need not have sufficient integrability to recover this exponent via the Sobolev-Morrey embedding.
\end{abstract}

\maketitle

\section{Introduction and results}

In this paper we analyze, in the super-dimensional case $p>n$, the relation between the regularity of the fundamental solution of the $p$-Laplacian, see \eqref{fund.solution} below, which solves in the sense of distributions
\begin{equation}\label{p.laplacian}
-\Delta_p u=-\divergence \bigl[{|Du|}^{p-2}Du\bigr]=\delta_0 \qquad\text{in $\R^n$, $n\geq2$,} 
\end{equation}
with $\delta_0$ denoting the Dirac delta, and that of solutions to measure-data equations with general structure,
\begin{equation}\label{eq:equation}
-\divergence A(x,Du)=\mu \qquad\text{in $\Omega$,}
\end{equation}
where $\Omega\subset\R^n$, $n\geq2$, is a bounded domain and $\mu$ is a signed Radon measure on $\Omega$. The nonlinearity $A\colon\Omega\times\R^n\to\R^n$ in \eqref{eq:equation} is assumed to be a Carath\'eodory vector field modeled upon the $p$-Laplacian, satisfying
\begin{equation}\label{eq:structure}
\langle A(x,\xi), \xi\rangle \geq\nu {|\xi|}^p,\qquad |A(x,\xi)|\leq L{|\xi|}^{p-1}
\end{equation}
for almost every $x\in\Omega$ and every $\xi\in\R^n$, for given ellipticity and growth constants $0<\nu\leq L$.

\medskip

Equations of the form \eqref{eq:equation}, with the $p$-Laplacian as the prototype, are classical and have been investigated for many decades: for $p=2$ the theory goes back to Stampacchia \cite{Stampacchia}, while for general $p$ we refer to the basic contributions \cite{BocGal,KilpelainenMaly,KuusiMingione,MingioneCZ} and the references therein. In particular, it is well known that in the range $2-1/n<p\leq n$ the fundamental solution and its gradient provide the model for the sharp endpoint estimates for solutions (taken in a suitable class of weak solutions) to \eqref{eq:equation} and their gradients; see \cite{BBGGPV, DHM,KuusiMingione}. In this paper, we show that this parallel extends to the range $p>n$, where local energy solutions satisfy a quantitative H\"older estimate with the same exponent as the fundamental solution.

\begin{theorem}\label{thm:main}
Let $p>n\geq 2$ and let $u\in W^{1,p}_{\rm loc}(\Omega)$ be a local energy solution to \eqref{eq:equation}, under the assumptions in \eqref{eq:structure}. Then $u\in C^{0,\gamma}_{\rm loc}(\Omega)$ with 
\begin{equation}\label{gamma}
\gamma=\frac{p-n}{p-1}\in (0,1);
\end{equation}
for every ball $B_{2R}(x_0)\Subset\Omega$ we have the local regularity estimate
\begin{equation}\label{eq:main}
[u]_{C^{0,\gamma}(B_{R/2}(x_0))}\leq c\biggl[\frac{1}{\nu R}\int_{B_{2R}(x_0)\setminus B_R(x_0)}|A(x,Du)|\dx+\frac{|\mu|(B_{2R}(x_0))}{\nu}\biggr]^{\frac1{p-1}}
\end{equation}
and, for every $0<\rho\leq R$, the energy decay estimate
\begin{equation}\label{eq:energy-decay}
\rho^{-\gamma}\int_{B_\rho(x_0)}{|Du|}^p\dx\leq c\biggl[R^{-\gamma}\int_{B_{2R}(x_0)}{|Du|}^p\dx+{\biggl[\frac{|\mu|(B_{2R}(x_0))}{\nu}\biggr]}^{p'}\biggr],
\end{equation}
where $c=c(n,p)$ in \eqref{eq:main} and $c=c(n,p,L/\nu)$ in \eqref{eq:energy-decay}.
\end{theorem}
Here $B_r(x_0)$ denotes the open ball of radius $r$ and center $x_0\in\Omega$, $|\mu|$ the total variation of $\mu$ and
\[
{[u]}_{C^{0,\gamma}(B_{R/2})}=\sup_{\substack{x,y\in B_{R/2},\\x\neq y}}\frac{|u(x)-u(y)|}{{|x-y|}^\gamma}
\]
is the H\"older seminorm. We also recall that under the structural assumptions in \eqref{eq:structure}, for $p>1$, a local energy solution to \eqref{eq:equation} is a function $u\in W^{1,p}_{\rm loc}(\Omega)$ satisfying the weak formulation
\begin{equation}\label{eq:weak}
\int_\Omega \big\langle A(x,Du), D\varphi\big\rangle\dx=\int_\Omega\varphi\,d\mu\qquad\text{for all }\varphi\in C^\infty_c(\Omega).
\end{equation}
The estimate \eqref{eq:main} also admits a formulation involving only the tangential gradients on the outer annulus, and the decay estimate can be specialized for the tangential energy only. Since the Sobolev-Morrey embedding on spheres maps $W^{1,p-1}$ into H\"older continuous functions with exponent $\gamma$, applying the maximum principle ensures that the oscillation of a solution on a ball is controlled by the tangential gradient on an outer annulus, modulo the total variation of $\mu$. This is the content of the following result:

\begin{theorem}\label{prop:tangential}
Let the assumptions of Theorem~\ref{thm:main} be in force. There exists a constant $c=c(n,p,L/\nu)$ such that for all balls $B_{2R}(x_0)\Subset\Omega$, there holds
\begin{equation}\label{eq:holder-tangential}
[u]_{C^{0,\gamma}(B_{R/2}(x_0))}\leq c\biggl[\frac1R\int_{B_{2R}(x_0)\setminus B_R(x_0)}{|D_\tau u|}^{p-1}\dx+\frac{|\mu|(B_{2R}(x_0))}{\nu}\biggr]^{\frac1{p-1}}
\end{equation}
and, for every $0<\rho\leq R$,
\begin{equation}\label{eq:energy-decay-tangential}
\rho^{-\gamma}\int_{B_\rho(x_0)}{|D_\tau u|}^p\dx\leq c\biggl[R^{-\gamma}\int_{B_{2R}(x_0)}{|D_\tau u|}^p\dx+{\biggl[\frac{|\mu|(B_{2R}(x_0))}{\nu}\biggr]}^{p'}\biggr].
\end{equation}
We denote by $D_\tau u$ the tangential gradient of $u$ with respect to spheres centered at $x_0$.
\end{theorem}

Estimate \eqref{eq:main} follows from \eqref{eq:holder-tangential} with $c=c(n,p,L/\nu)$, while the Appendix improves this to $c=c(n,p)$. Sharpness of both exponents in Theorem~\ref{thm:main} is shown by the fundamental solution: setting $c_{n,p}:=(\mathcal H^{n-1}(\partial B_1))^{-1/(p-1)}$, its explicit expression is given by
\begin{equation}\label{fund.solution}
\mathcal G_p(x)=-c_{n,p}
\begin{cases}
\displaystyle \frac1\gamma\,{|x|}^\gamma, & \text{if $p>1$, $p\neq n$}\\[3mm]
\displaystyle \log |x|, & \text{if $p=n$}
\end{cases},\qquad\qquad
\gamma:=\frac{p-n}{p-1},
\end{equation}
 for every $p>1$ and $x\neq 0$ (extended continuously at the origin when $p>n$). $\mathcal G_p$ satisfies \eqref{p.laplacian} in the sense of distributions for every $p>1$, see \cite[p.~53]{Lindqvist}, and it has H\"older exponent $\gamma$ at the origin if $p>n$. We also show in Remark~\ref{rem:optimal} that $\gamma$ is the largest exponent independent of the ellipticity ratio even for the homogeneous equation, when $\mu\equiv 0$. It is easily seen that
\[
D\mathcal G_p(x)=-c_{n,p}{|x|}^{\gamma-1}\frac{x}{|x|},\qquad |D\mathcal G_p(x)|=c_{n,p}{|x|}^{\gamma-1},\qquad x\neq 0,
\]
whence radial integration gives $\int_{B_\rho(0)}{|D\mathcal G_p|}^p\dx=c(n,p)\rho^\gamma$ if $p>n$. Moreover, $\mathcal G_p$ locally belongs to $W^{1,p}(\R^n)$ if and only if $p>n$ and locally belongs to $W^{1,1}(\R^n)$ if and only if $p>2-1/n$; for $1<p\leq 2-1/n$, the flux ${|D\mathcal G_p|}^{p-2}D\mathcal G_p$ is still locally integrable and its negative divergence equals $\delta_0$ in the sense of distributions. 

\medskip

Finally, we highlight that the argument leading to Theorem~\ref{prop:tangential} is not limited to the range $p>n$: in the borderline case $p=n$ it indeed yields a logarithmic modulus of continuity for solutions of the homogeneous equation. The assumption $\mu\equiv0$ cannot be dispensed with, even in the energy class: indeed, for $n\geq2$, the function
\[
u(x)=\log\log\frac{e}{|x|},\qquad 0<|x|<1,
\]
belongs to $W^{1,n}(B_1)$ and is unbounded, while $-\Delta_n u\in L^1(B_1)$ in the sense of distributions on $B_1$.

\begin{proposition}\label{prop:borderline}
Let $n\geq2$ and let $v\in W^{1,n}(B_{2R}(x_0))$ be a local energy solution to \eqref{eq:equation} with $\mu\equiv0$ in $B_{2R}(x_0)$, under the assumptions in \eqref{eq:structure} with $p=n$. Then the continuous representative of $v$ satisfies
\begin{equation}\label{eq:log-modulus}
{|v(x)-v(y)|}^{n-1}\log\frac{R}{|x-y|}\leq \frac{c(n)}{\nu R}\int_{B_{2R}(x_0)\setminus B_R(x_0)}|A(x,Dv)|\dx
\end{equation}
for all $x,y\in B_{R/2}(x_0)$ with $x\neq y$.
\end{proposition}
The constant in \eqref{eq:log-modulus} does not depend on the ellipticity ratio, in analogy with \eqref{eq:main}; the power $n-1$ on the left-hand side, in place of the power $n$ given by the classical oscillation lemma for monotone Sobolev functions ( see \cite{KMV,Manfredi}) reflects the same gain from $p$ to $p-1$ that produces the exponent $\gamma$ when $p>n$.

\medskip

Several previous results are related to Theorem~\ref{thm:main}. For the model $p$-Laplacian with nonnegative measure data, the H\"older regularity with exponent $\gamma$ follows from Kilpel\"ainen-Zhong \cite[Theorem~1.14]{KilpelainenZhong}; the extension to signed measures follows by the same comparison argument, see also the proof of \cite[Theorem 5.8]{TuholaVarpanen}. For signed measures, the same regularity also follows, by approximation, from Kuusi and Mingione \cite[Theorem~5.1, estimate~(5.2)]{KuusiMingioneUniversal}, taking $\alpha=\gamma$ so that $p-\alpha(p-1)=n$. For general operators of the form \eqref{eq:equation}-\eqref{eq:structure}, in both the result of Kilpel\"ainen and Zhong and the signed measure estimate in \cite{KuusiMingioneUniversal} it is necessary that the desired exponent lies strictly below a H\"older exponent for solutions of the corresponding homogeneous equation. For measure data of one sign, the exponent $\gamma$ also follows by taking $a\equiv0$ and $q=p$ in \cite[Proposition~5.1]{HastoOk} by H\"ast\"o and Ok; that preprint appeared during the preparation of the present paper, and the approaches are independent.

\medskip

Regarding the concept of solution, when $p>n$, $\mu$ acts continuously on $W^{1,p}_0(B)$ for every ball $B\Subset\Omega$ and if $A(x,\cdot)$ is strictly monotone, the usual monotonicity methods then give a unique energy solution in $B$ for fixed Dirichlet data. When $1<p\leq n$, signed Radon measures need not belong to the dual of the natural energy space $W^{1,p}_0(B)$, even on balls $B\Subset\Omega$. Distributional solutions to \eqref{eq:equation} can be found on each such ball, once the zero Dirichlet datum is fixed, under the usual strict monotonicity assumptions, by approximation arguments (with $Du$ understood as the generalized gradient defined by truncation when $p\leq 2-1/n$) and, due to the low integrability of such very weak solutions, uniqueness may fail in the larger class of distributional solutions, see \cite{SerrinPathological,ColomboTione}. For $2-1/n<p\leq n$, the function $\mathcal G_p-\mathcal G_p(e_1)$ is the unique solution obtained as a limit of approximations (SOLA) to \eqref{p.laplacian} in $B_1$ with zero boundary values, see \cite[Theorem~2.1]{KichenassamyVeron} and \cite{KKT}, and the same fact is evident, upon replacing SOLA with energy solution, when $p>n$: $\delta_0\in W^{-1,p'}(B_1)$ by Morrey's embedding and uniqueness follows from the strict monotonicity of $\xi\mapsto{|\xi|}^{p-2}\xi$.

\medskip

The basic references for sharp gradient regularity of SOLAs in rearrangement invariant spaces in the case $p\leq n$ are the papers by B\'enilan, Boccardo, Gallou\"et, Gariepy, Pierre and V\'azquez~\cite{BBGGPV} for $p<n$ and by Dolzmann, Hungerb\"uhler and M\"uller~\cite{DHM} (also handling a suitable class of systems) for the more challenging case $p=n$. These global estimates hold for $|\mu|(\Omega)<\infty$, under appropriate structural and domain assumptions. For $p<n$, the bounds for $u$ and $Du$ are expressed in terms of Marcinkiewicz spaces; for $p=n$, the solution belongs to $\mathrm{BMO}$ and its gradient to $\mathcal M^n$. Recalling that
\[
f\in \mathcal M^q(U)\qquad\iff\qquad \sup_{\lambda>0}\lambda^q\bigl|\{x\in U:|f(x)|>\lambda\}\bigr|<\infty,
\]
the gradient estimate for $p\leq n$ reads
\[
Du \in \mathcal M^{\frac n{1-\gamma}}(\Omega)
\]
for solutions obtained by approximation in the Dirichlet problem with zero boundary data. We also mention the seminal contribution \cite{BocGal} in Lebesgue spaces by Boccardo and Gallou\"et, \cite{DMOP} by Dal Maso, Murat, Orsina and Prignet for the treatment of general measures, and the local gradient estimate of Mingione in the borderline case $p=n$, see \cite[Theorem~1.8]{MingioneCZ}.

\medskip

The quantitative H\"older exponent $\gamma$ in \eqref{fund.solution} improves on the exponent $1-n/p$ given by Sobolev-Morrey's embedding theorem; $\gamma=1-(n-1)/(p-1)$ is the Sobolev-Morrey exponent for $W^{1,p-1}$ on the spheres. At this point it is natural to wonder whether the improved H\"older regularity in Theorem~\ref{thm:main} also follows from an embedding theorem, and a quick computation ($1-n/q_*=\gamma$ for $q_*=n(p-1)/(n-1)$) shows that the corresponding weak integrability exponent for $Du$, guaranteeing by the Sobolev-Lorentz embedding by Costea \cite[Theorem~5.6(ii)]{Costea} that $u\in C^{0,\gamma}$, is precisely the critical one for $D\mathcal G_p$. The fact that the gain in gradient integrability can be arbitrarily small when the ellipticity ratio is large appears to be well known to specialists; however, we have been unable to find a precise reference for this assertion for general $p$ even for the weighted $p$-Laplacian with a scalar measurable coefficient; for completeness, we give a short proof based on the rank-one constructions of Astala, Faraco and Sz\'ekelyhidi~\cite{AFS} and Faraco~\cite{Faraco}.

\begin{proposition}\label{prop:gradient-counterexample}
Let $n\geq2$, $1<p<\infty$ and $\delta>0$. There exist a measurable coefficient $a:B_1(0)\to[\nu,L]$ with $0<\nu\leq L$, a finite signed Radon measure $\mu$ on $B_1(0)$ and an energy solution $u\in W^{1,p}(B_1(0))$ to
\begin{equation}\label{eq:counterexample}
-\operatorname{div}\bigl(a(x){|Du|}^{p-2}Du\bigr)=\mu \qquad\text{in }B_1(0)
\end{equation}
such that $u\in C^{0,\gamma}_{\rm loc}(B_1(0))$ if $p>n$, with $\gamma$ as in \eqref{fund.solution}, but
\begin{equation}\label{eq:counterexample.energy}
Du\notin L^{p(1+\delta)}(B_r(0)) \qquad\text{for every }0<r<1.
\end{equation}
For $0<\delta\leq1$, the coefficient can be chosen with $L/\nu\leq c(p)\delta^{-p}$.
\end{proposition}
Hence, for $p>n$, the largest H\"older exponent, independent of $L/\nu$, that can be inferred from gradient integrability using only the Sobolev-Morrey embedding is $1-n/p$.

\begin{remark}\label{rem:Linfty}
{\rm
Even when $1<p\leq n$, the measure $\mu$ in our example belongs to $(W^{1,p}_0(B_1))^*$, since $u\in W^{1,p}(B_1)$; whence $\mu=\operatorname{div}G$ for some $G\in L^{p'}(B_1;\mathbb R^n)$. The construction however shows that $G$ can in fact be chosen in $L^\infty(B_1;\mathbb R^n)$. Moreover, the obstruction to a uniform higher integrability estimate is already present for homogeneous equations: indeed, for each $\delta>0$, the construction provides coefficients $b_k$ with fixed ellipticity bounds and solutions $w_k$ satisfying
\[
-\operatorname{div}\bigl(b_k|Dw_k|^{p-2}Dw_k\bigr)=0
\quad\text{in }B_1,
\qquad
w_k=x_1\quad\text{on }\partial B_1,
\]
such that
\[
\sup_k\int_{B_1}|Dw_k|^p\,dx<\infty, \qquad \int_{B_{1/2}}|Dw_k|^{p(1+\delta)}\,dx\longrightarrow\infty.
\]
}
\end{remark}

\subsection{Ideas of the proof} The proofs of Theorems~\ref{thm:main} and~\ref{prop:tangential} proceed in two steps: we first establish the results for $\mu\equiv0$, and then treat general measures by comparison methods. For homogeneous equations, the result is a consequence of a suitable combination of a Sobolev-type inequality and an energy estimate, obtained by appropriately testing the weak formulation of the equation; this follows a general paradigm in H\"older regularity proofs, the prominent example being the De Giorgi method for equations with measurable coefficients. In our case the Sobolev-type inequality is the Sobolev-Morrey inequality on spheres, which only requires $p>n-1$, while the energy estimate is a Caccioppoli-Stampacchia estimate that retains the tangential gradient information. The first estimate allows one to replace $n$ with $n-1$, the latter $p$ with $p-1$ in the exponent obtained by applying Morrey's embedding, and these two estimates are merged using the maximum principle, which  ensures that a certain truncation has the same oscillation on each sphere $\partial B_s$, see \eqref{balls.oscillation}. The assumption $p>n$ enters only at the end, to obtain a positive H\"older exponent; for $p=n$ the same scheme gives the logarithmic estimate of Proposition~\ref{prop:borderline}.  Our use of the spherical inequality was inspired by the work of Bella and Sch\"affner~\cite{BellaSchaffner} and Hirsch and Sch\"affner~\cite{HirschSchaffner} on functionals with $(p,q)$-growth; during the final stages of this work, we learned of the related work of Koskela, Manfredi and Villamor~\cite{KMV}, who combine the same ingredients, namely the maximum principle and the Sobolev embedding on spheres. Our results were obtained independently, as they originated from the analysis of the super-dimensional case $p>n$ in the double phase measure data paper \cite{Baroni}.

Our comparison strategy, which transfers regularity from the homogeneous equation to the inhomogeneous one via an appropriate lifting, initially requires that $A(\,\cdot\,)$ is uniformly $p$-monotone; removing this restriction to establish the result solely under \eqref{eq:structure} entails further work, namely, constructing a uniformly $p$-monotone vector field that agrees with $A(\,\cdot\,)$ along $Du$. We think that this result may be of independent interest. 

\section{The proofs}

In the proofs of Theorems~\ref{thm:main}-\ref{prop:tangential} we will always assume $p>n$. We start with the standard Caccioppoli estimate for solutions to \eqref{eq:equation}: for concentric balls $B_r\subset B_s\Subset\Omega$ with $r<s$ and any $k\in\R$, testing \eqref{eq:weak} with $(u-k)\eta^p$, $\eta$ a standard cut-off, and applying Young's inequality gives
\begin{equation}\label{Caccioppoli}
\int_{B_r}{|Du|}^p\dx\leq \frac{c}{(s-r)^p}\int_{B_s}{|u-k|}^p\dx+\frac{c}{\nu}\int_{B_s}|u-k|\,d|\mu|, 
\end{equation}
with $c\equiv c(n,p,L/\nu)$.

\subsection{The homogeneous equation}\label{sec:homogeneous}

For $B_R\equiv B_R(x_0)\Subset B_{2R}\equiv B_{2R}(x_0)\Subset\Omega$ and $p\geq n$, let $v\in W^{1,p}(B_{2R})$ be a local energy solution to \eqref{eq:equation} with $\mu\equiv 0$ in $B_{2R}$ under the assumptions in \eqref{eq:structure}; $v$ has a continuous representative, by Sobolev-Morrey embedding if $p>n$ and by \cite{Manfredi} if $p=n$, and we shall always refer to it. As mentioned, the first ingredient in the proofs of Theorems \ref{thm:main} and \ref{prop:tangential} is an appropriate Caccioppoli-Stampacchia estimate, and therefore we need to introduce the classic Stampacchia truncation operators \cite{Stampacchia}: for $h\in\R$ and $k>0$, we set
\begin{equation}\label{Thk}
T_{h,k}\colon\R\to[0,k],\qquad T_{h,k}(t)=\min\{k,(t-h)_+\}. 
\end{equation}
\begin{lemma}[Caccioppoli inequality for truncations]\label{lem:strip}
If $v\in W^{1,p}(B_{2R})$ is a local energy solution to the homogeneous version of \eqref{eq:equation}, then for every $h\in \R$, $k>0$ and $0<\varrho<\sigma\leq 2R$ we have
\begin{equation}\label{eq:hom-strip}
\nu\int_{B_\varrho}{|DT_{h,k}(v)|}^p\dx\leq\frac{k}{\sigma-\varrho}\int_{B_{\sigma}\setminus B_\varrho}\bigl|A(x,Dv)\bigr|\dx,
\end{equation}
where all the balls are centered at $x_0$.
\end{lemma}

\begin{proof}
Let $\eta$ be a radial Lipschitz function, equal to one on $B_\varrho$, zero outside $B_\sigma$, and decreasing linearly in the radial variable otherwise. Testing the weak formulation with $T_{h,k}(v)\eta\in W^{1,p}_0(B_{2R})$ gives
\[
\nu\int_{B_\varrho}{|DT_{h,k}(v)|}^p\dx\leq -\int_{B_\sigma\setminus B_\varrho}\big\langle T_{h,k}(v)A(x,Dv),D\eta\big\rangle\dx\leq \frac{k}{\sigma-\varrho}\int_{B_\sigma\setminus B_\varrho}|A(x,Dv)|\dx.
\]
\end{proof}

\begin{proposition}\label{prop:hom}
Let $p>n$; every $v\in W^{1,p}(B_{2R}(x_0))$ as in Lemma \ref{lem:strip} satisfies
\begin{equation}\label{eq:hom-holder}
{[v]}_{C^{0,\gamma}(B_{R/2})}\leq c(n,p){\biggl(\frac{1}{\nu R}\int_{B_{2R}(x_0)\setminus B_R(x_0)}|A(x,Dv)|\dx\biggr)}^{\frac1{p-1}}.
\end{equation}
\end{proposition}

\begin{proof}
Fix $x,y\in B_{R/2}$ with $r:=|x-y|>0$ and choose levels
\begin{equation}\label{levels.hk}
h=\min\{v(x),v(y)\},\qquad k=|v(x)-v(y)|,\qquad \text{so that}\qquad h+k=\max\{v(x),v(y)\};
\end{equation}
we can assume without loss of generality that $k>0$ too. For every $r<s<R$, both $x,y\in B_s(x)\subset B_{3R/2}$, and the maximum and minimum principles give
\begin{equation}\label{balls.oscillation}
\min_{\partial B_s(x)}T_{h,k}(v)=0,\qquad \max_{\partial B_s(x)}T_{h,k}(v)=k=\osc_{\partial B_s(x)}T_{h,k}(v); 
\end{equation}
for almost every such $s$, the restriction of $T_{h,k}(v)$ to $\partial B_s(x)$ belongs to $W^{1,p}(\partial B_s(x))$ and, for $\mathcal H^{n-1}$-a.e. $z\in \partial B_s(x)$,
\[
D_\tau T_{h,k}(v)(z)=DT_{h,k}(v)(z)-\Bigl\langle DT_{h,k}(v)(z),\frac{z-x}{|z-x|}\Bigr\rangle\frac{z-x}{|z-x|}.
\]
Since $p>n-1$, Sobolev-Morrey's inequality on the connected sphere $\partial B_s(x)$, see \cite[Lemma 2.10]{MalyZiemer}, gives, after taking $p$-th powers,
\begin{equation}\label{before.integrating}
\frac{k^p}{s^{p-n+1}}\leq c(n,p)\int_{\partial B_s(x)}{|D_\tau T_{h,k}(v)|}^p\,d\mathcal H^{n-1}\qquad\text{for a.e. }s\in(r,R).
\end{equation}
Suppose first that $r\leq R/4$: integrating \eqref{before.integrating} in $s$ over $(r,2r)$ and using $B_{2r}(x)\subset B_R$ we find
\[
{|v(x)-v(y)|}^p\leq c\, r^{p-n}\int_{B_{2r}(x)\setminus B_r(x)}{|D_\tau T_{h,k}(v)|}^p\dx\leq c\, {|x-y|}^{p-n}\int_{B_R}{|DT_{h,k}(v)|}^p\dx .
\]
Now we apply \eqref{eq:hom-strip} between $B_R$ and $B_{2R}$ and cancel $|v(x)-v(y)|$ on both sides; we obtain
\[
{|v(x)-v(y)|}^{p-1}\leq c\, {|x-y|}^{p-n}\frac{1}{\nu R}\int_{B_{2R}(x_0)\setminus B_R(x_0)}|A(x,Dv)|\dx .
\]
For arbitrary $x,y\in B_{R/2}$, divide the line segment between them into four equal parts and sum up the corresponding four estimates, after taking $(p-1)$-th roots; recalling the expression for $\gamma$ proves \eqref{eq:hom-holder}.
\end{proof}

\begin{proof}[Proof of Proposition~\ref{prop:borderline}]
Let $x,y\in B_{R/2}$ and choose $h,k,r$ as in \eqref{levels.hk}; we can assume $k>0$, $r>0$. We apply \eqref{before.integrating} with $p=n$, since the argument used to prove it only uses $p>n-1$ and the continuity of $v$. Integrating \eqref{before.integrating} over $s\in(r,R)$, using that $B_s(x)\subset B_{3R/2}$ and  \eqref{eq:hom-strip} with $\varrho=3R/2$ and $\sigma=2R$, we obtain
\[
k^n\log\frac{R}{r}\leq c(n)\int_{B_{3R/2}}{|DT_{h,k}(v)|}^n\dx\leq \frac{c(n)\,k}{\nu R}\int_{B_{2R}\setminus B_{3R/2}}|A(x,Dv)|\dx,
\]
and \eqref{eq:log-modulus} follows by dividing by $k$ and enlarging the domain of integration.
\end{proof}

\begin{remark}
{\rm 
Using \eqref{eq:hom-strip} with $\varrho=R$, $\sigma=5R/4$ in the proof of Proposition~\ref{prop:hom}, we obtain the first inequality in
\[
{[v]}_{C^{0,\gamma}(B_{R/2})}\leq c(n,p)\biggl[\frac{1}{\nu R}\int_{B_{5R/4}\setminus B_R}|A(x,Dv)|\dx\biggr]^{\frac1{p-1}}\leq c\, R^{-\gamma}\osc_{B_{3R/2}}v,
\]
while the second inequality follows from the growth bound and the Caccioppoli inequality \eqref{Caccioppoli} applied to $v$ with $\mu=0$ and $k=\inf_{B_{3R/2}}v$. To estimate the last term, we observe that for almost every $s\in(3R/2,2R)$, the maximum principle and Sobolev-Morrey's inequality on $\partial B_s(x_0)$ give
\[
\osc_{B_{3R/2}}v\leq\osc_{\partial B_s(x_0)}v \leq c\, R^\gamma{\biggl(\int_{\partial B_s(x_0)}{|D_\tau v|}^{p-1}\,d\mathcal H^{n-1}\biggr)}^\frac1{p-1},
\]
where $D_\tau$ denotes the tangential gradient with respect to spheres centered at $x_0$. Averaging in $s$ we find
\begin{equation}\label{eq:hom-tangential}
[v]_{C^{0,\gamma}(B_{R/2})}\leq c\biggl[\frac1R\int_{B_{2R}\setminus B_R}{|D_\tau v|}^{p-1}\dx\biggr]^{\frac1{p-1}},
\end{equation}
where $c=c(n,p,L/\nu)$.
}
\end{remark}

\begin{remark}\label{rem:optimal}
\normalfont
The exponent $\gamma$ in \eqref{gamma} is optimal independently of the ellipticity ratio even for the homogeneous equation. To see this, fix $\gamma<\beta<1$ and set $v(x)=|x|^{\beta-1}x_1$ in $B_1$, extended by zero at the origin; since $\beta>\gamma>1-n/p$, we have $v\in W^{1,p}(B_1)$. We define
\[
F(x)=|x|^{(\beta-1)(p-1)}\left[\frac{x_1x}{|x|^2}+\frac{(p-1)\beta+n-p}{n-1}\Bigl(e_1-\frac{x_1x}{|x|^2}\Bigr)\right],\qquad x\neq 0;
\]
the product rule for the divergence gives $\operatorname{div}({x_1x}/{|x|^2})={(n-1)x_1}/{|x|^2}$ and in turn
\[
\operatorname{div}F(x)=|x|^{(\beta-1)(p-1)-2}x_1\bigl[(\beta-1)(p-1)+(n-1)-\bigl((p-1)\beta+n-p\bigr)\bigr]=0
\] 
for $x\neq 0$. Moreover, $\operatorname{div}F=0$ in $B_1$ in the sense of distributions, since
\[
\int_{\partial B_r}|F|\,d\mathcal H^{n-1}\leq c\, r^{(p-1)\beta+n-p}\longrightarrow 0\qquad\text{as }r\searrow 0.
\]
We have $\beta|x|^{\beta-1}\leq |Dv(x)|\leq |x|^{\beta-1}$ thanks to 
\[
Dv(x)=|x|^{\beta-1}\biggl[\beta\frac{x_1x}{|x|^2}+\Bigl(e_1-\frac{x_1x}{|x|^2}\Bigr)\biggr],\qquad \text{whence} \qquad \langle F,Dv\rangle\geq \nu_\beta |Dv|^p,\quad |F|\leq L_\beta |Dv|^{p-1} 
\]
for some $0<\nu_\beta\leq L_\beta$: $(p-1)\beta+n-p>0$ and the radial and tangential components are orthogonal. We now apply the construction of Lemma \ref{lem:monotone-field} below with $u=v$ and $F$ in place of $A(x,Du)$, and this guarantees a uniformly $p$-monotone field $A(\,\cdot\,)$ satisfying \eqref{eq:structure}, \eqref{eq:p-monotonicity} and such that $A(x,Dv)=F$; $v$ solves the homogeneous equation $-\operatorname{div} A(x,Dv)=0$ but fails to be H\"older continuous at the origin with any exponent larger than $\beta$. Letting $\beta\searrow\gamma$ thus proves the claim.
\end{remark}

\subsection{Comparison in the presence of a measure}\label{sec:comparison}

For any ball $B_s\Subset\Omega$, every function $\varphi\in W^{1,p}_0(B_s)$ admits a continuous representative that vanishes on $\partial B_s$ and satisfies
\begin{equation}\label{eq:zero-morrey}
\|\varphi\|_{L^\infty(B_s)}\leq c(n,p)s^{1-\frac np}\|D\varphi\|_{L^p(B_s)}.
\end{equation}
Since $p>n$, convergence in $W^{1,p}_0(B_s)$ forces uniform convergence, which allows us to extend \eqref{eq:weak} by density to every $\varphi\in W^{1,p}_0(B_s)$, where the test function is identified with its continuous representative in the integral against $\mu$.

\begin{lemma}[Comparison on a ball]\label{lem:comparison}
Assume that, in addition to satisfying \eqref{eq:structure}, $A(\,\cdot\,)$ also satisfies, for a parameter $\kappa>0$,
\begin{equation}\label{eq:p-monotonicity}
\bigl\langle A(x,\xi_1)-A(x,\xi_2),\xi_1-\xi_2\bigr\rangle\geq\kappa {|\xi_1-\xi_2|}^p.
\end{equation}
Let $u\in W^{1,p}_{\rm loc}(\Omega)$ be an energy solution to \eqref{eq:equation} and $v\in u+W^{1,p}_0(B_R)$ be the homogeneous solution in $B_R$, for a ball $B_R\equiv B_R(x_0)\Subset\Omega$. Then we have
\begin{equation}\label{eq:sup-comparison}
\|u-v\|_{L^\infty(B_R)}\leq c\,R^\gamma \biggl[\frac{|\mu|(B_R)}\kappa\biggr]^{\frac1{p-1}},\qquad \int_{B_R}{|Du-Dv|}^p\dx\leq c\, R^\gamma \biggl[\frac{|\mu|(B_R)}\kappa\biggr]^{p'},
\end{equation}
for a constant $c$ depending only on $n$ and $p$. Moreover,
\begin{equation}\label{eq:holder-comparison}
{[u-v]}_{C^{0,\gamma}(B_R)}\leq c\biggl[\frac{|\mu|(B_R)}\kappa\biggr]^{\frac1{p-1}}.
\end{equation}\end{lemma}

\begin{proof}
The theory of monotone operators on $W^{1,p}_0(B_R)$ ensures existence and uniqueness of $v$. It is standard to see that 
\[
\kappa\int_{B_R}{|Du-Dv|}^p\dx\leq \int_{B_R}(u-v)\,d\mu\leq |\mu|(B_R)\|u-v\|_{L^\infty(B_R)}
\]
testing the difference of the two equations with $u-v$ and using assumption \eqref{eq:p-monotonicity}. Raising the inequality \eqref{eq:zero-morrey} to the power $p$, inserting the estimate in the last display and simplifying $\|u-v\|_\infty$ (when it is non-zero) yields the first estimate in \eqref{eq:sup-comparison}. Substituting this bound into the preceding display gives the second one.

To prove \eqref{eq:holder-comparison}, we fix $h\in\R$ and $k>0$, and we consider the truncated function $\psi=T_{h,k}(u-v)-T_{h,k}(0)$: note that $\psi$ has zero boundary trace and satisfies $|\psi|\leq k$, even in the case where $h<0<h+k$. Using $\psi$ as a test function in the difference of the equations leads to
\begin{equation}\label{eq:comparison-strip}
\int_{B_R}{|D\psi|}^p\dx=\int_{\{h<u-v<h+k\}\cap B_R}{|Du-Dv|}^p\dx\leq\frac1\kappa \int_{B_R}|\psi|\,d|\mu|\leq k\, \frac{|\mu|(B_R)}\kappa.
\end{equation}
We set $w=u-v$ and fix two points $x,y\in B_R$ such that $w(x)\neq w(y)$; we choose the same levels as in \eqref{levels.hk} with $w$ in place of $v$ and we apply Morrey's inequality to $\psi$: this gives
\begin{equation}\label{morrey.psi}
{\bigl|\psi(x)-\psi(y)\bigr|}^p={\bigl|T_{h,k}(w(x))-T_{h,k}(w(y))\bigr|}^p=k^p\leq c\,{|x-y|}^{p-n}\int_{B_R}{|D\psi|}^p\dx 
\end{equation}
because of $T_{h,k}(h)=0$ and $T_{h,k}(h+k)=k$. Inserting now \eqref{eq:comparison-strip} into \eqref{morrey.psi}, dividing both sides by $k$ and taking the $(p-1)$-th root of both sides establishes \eqref{eq:holder-comparison}.
\end{proof}

If $A(\,\cdot\,)$ additionally satisfies \eqref{eq:p-monotonicity}, the tangential estimate \eqref{eq:holder-tangential} now follows.
\begin{proof}[Proof of \eqref{eq:holder-tangential} with $\kappa$ in place of $\nu$  under the additional assumption \eqref{eq:p-monotonicity}]
Let $v\in u+W^{1,p}_0(B_{2R})$ be the solution in $B_{2R}$ to the homogeneous problem, as in Lemma \ref{lem:comparison}, for some ball $B_{2R}\equiv B_{2R}(x_0)\Subset\Omega$. We use the triangle inequality and \eqref{eq:holder-comparison} and \eqref{eq:hom-tangential} to estimate
\[
{[u]}_{C^{0,\gamma}(B_{R/2})}\leq {[u-v]}_{C^{0,\gamma}(B_{R/2})}+{[v]}_{C^{0,\gamma}(B_{R/2})}\leq c\biggl[\frac1R\int_{B_{2R}\setminus B_R}{|D_\tau v|}^{p-1}\dx+\frac{|\mu|(B_{2R})}{\kappa}\biggr]^{\frac1{p-1}},
\]
with $c\equiv c(n,p,L/\nu)$. To replace the dependence on $D_\tau v$ with that on $D_\tau u$ on the right-hand side, we employ the triangle inequality and we observe that $|D_\tau v-D_\tau u|\leq |Dv-Du|$ and the comparison \eqref{eq:sup-comparison} and H\"older's inequality give
\[
\int_{B_{2R}}{|Du-Dv|}^{p-1}\dx\leq c\,R^{\frac np}\left(\int_{B_{2R}}{|Du-Dv|}^p\dx\right)^{\frac1{p'}}\leq c\,R^{\frac np+\frac\gamma{p'}} \frac{|\mu|(B_{2R})}\kappa=c\,R\frac{|\mu|(B_{2R})}\kappa;
\]
thus
\[
\frac1R\int_{B_{2R}\setminus B_R}{|D_\tau v|}^{p-1}\dx
\leq \frac{c}{R}\int_{B_{2R}\setminus B_R}{|D_\tau u|}^{p-1}\dx+c\,\frac{|\mu|(B_{2R})}{\kappa}.
\]\end{proof}

To prove \eqref{eq:holder-tangential} under the sole assumptions \eqref{eq:structure}, it suffices now to construct a uniformly $p$-monotone field $\mathcal A$ such that $\mathcal A(x,Du)=A(x,Du)$ almost everywhere, since the weak formulation only involves the values of $A(\,\cdot\,)$ at $Du$. We do this in the following Lemma, inspired by \cite[Section~3]{IwSb01}, perturbing the $p$-Laplacian vector field.

\begin{lemma}\label{lem:monotone-field}
Let $u\in W^{1,p}_{\rm loc}(\Omega)$ and let $A(\,\cdot\,)$ satisfy \eqref{eq:structure} for $p>1$. There exists a Carath\'eodory field $\mathcal A(\,\cdot\,)$ such that $\mathcal A(x,Du(x))=A(x,Du(x))$ almost everywhere in $\Omega$ and
\begin{equation}\label{ell.growth.mathcalA}
\langle\mathcal A(x,\xi), \xi\rangle\geq\frac{\nu}{2}{|\xi|}^p, \qquad |\mathcal A(x,\xi)|\leq\Lambda {|\xi|}^{p-1}, 
\end{equation}
for all $\xi\in\R^n$, where $\Lambda/\nu$ depends only on $p$ and $L/\nu$. Moreover, $\mathcal A(\,\cdot\,)$ satisfies for all $\xi_1,\xi_2\in\R^n$,
\[
\bigl\langle\mathcal A(x,\xi_1)-\mathcal A(x,\xi_2),\xi_1-\xi_2\bigr\rangle\geq c(p)\nu {\bigl(|\xi_1|+|\xi_2|\bigr)}^{p-2}|\xi_1-\xi_2|^2,
\]
which in turn implies \eqref{eq:p-monotonicity} with $\kappa=c(p)\nu$ when $p\geq2$. Here the right-hand side is understood to be zero when $\xi_1=\xi_2=0$.
\end{lemma}

\begin{proof}
Fix a representative in the class of $Du$ and on the set $\{x\in\Omega: Du(x)\neq0\}$ let
\[
 b(x)=\frac{2A(x,Du(x))}{\nu{|Du(x)|}^{p-1}}-e(x)\qquad\text{with}\qquad e(x)=\frac{Du(x)}{|Du(x)|},
\]
and set $e(\,\cdot\,)=b(\,\cdot\,)=e_1$ on $\{x\in\Omega: Du(x)=0\}$; we have $\langle b(x), e(x)\rangle \geq1$ and $|b(x)|\leq2L/\nu+1$ for almost all $x\in\Omega$. For almost every $x\in\Omega$ and all $\xi\in\R^n$ we define the vector field 
\begin{equation}\label{eq:monotone-field}
\mathcal A(x,\xi)=\frac{\nu}{2}\biggl[{|\xi|}^{p-2}\xi+\frac{{|\langle b(x),\xi\rangle|}^{p-2}\langle b(x), \xi\rangle}{\langle b(x), e(x)\rangle^{p-1}}\,b(x)\biggr],
\end{equation}
which turns out to be measurable in $x$ and continuous in $\xi$. The growth condition in \eqref{ell.growth.mathcalA}, with $\Lambda=\nu[1+(2L/\nu+1)^p]/2$, immediately follows from the bounds on $b$ and $\langle b, e\rangle$; the coercivity follows by taking the inner product with $\xi$. To prove the equality, we observe that on the set $\{Du\neq0\}$ we have $\langle b(x), Du(x)\rangle=|Du(x)|\langle b(x), e(x)\rangle$, and therefore
\[
\mathcal A(x,Du(x))=\frac{\nu{|Du(x)|}^{p-1}}{2}\bigl(e(x)+b(x)\bigr)=A(x,Du(x)),
\]
while the same identity holds trivially on $\{Du=0\}$. Finally, the contribution of the second term in brackets in \eqref{eq:monotone-field} is monotone, since $t\mapsto {|t|}^{p-2}t$ is increasing: setting $s_k=\langle b(x),\xi_k\rangle$ for $k=1,2$, it holds
\[
\frac{({|s_1|}^{p-2}s_1-{|s_2|}^{p-2}s_2)(s_1-s_2)}{\langle b(x),e(x)\rangle^{p-1}}\geq 0.
\]
Hence, for all $\xi_1,\xi_2\in\R^n$, the stated monotonicity for $\mathcal A(\,\cdot\,)$ follows from the standard weighted monotonicity of the $p$-Laplacian, see for instance \cite[(2.1)]{KuusiMingioneUniversal}, as
\[
\big\langle\mathcal A(x,\xi_1)-\mathcal A(x,\xi_2),\xi_1-\xi_2\big\rangle\geq\frac{\nu}{2}\big\langle{|\xi_1|}^{p-2}\xi_1-{|\xi_2|}^{p-2}\xi_2,\xi_1-\xi_2\big\rangle.
\]
\end{proof}

\begin{proof}[Proof of Theorem~\ref{prop:tangential}]
Since $\mathcal A(x,Du)=A(x,Du)$ almost everywhere, where  $\mathcal A$ is the field given by Lemma~\ref{lem:monotone-field}, $u$ is a local energy solution of $-\operatorname{div}\mathcal A(x,Du)=\mu$ in $\Omega$ too. Applying the tangential estimate just proved to $\mathcal A$, with $\kappa=c(p)\nu$, gives \eqref{eq:holder-tangential} where $c=c(n,p,L/\nu)$ by Lemma~\ref{lem:monotone-field}. To prove \eqref{eq:energy-decay-tangential}, it suffices to consider radii $0<\rho\leq R/4$: since $B_{2\rho}\subseteq B_{R/2}$, we have $\osc_{B_{2\rho}}u\leq (4\rho)^\gamma [u]_{C^{0,\gamma}(B_{R/2})}$. Applying \eqref{Caccioppoli} on $B_\rho\subset B_{2\rho}$ with $k=\inf_{B_{2\rho}}u$ and using Young's inequality gives
\[
\rho^{-\gamma}\int_{B_\rho}{|Du|}^p\dx\leq c[u]_{C^{0,\gamma}(B_{R/2})}^p+c\biggl[\frac{|\mu|(B_{2\rho})}{\nu}\biggr]^{p'},
\]
which in turn implies
\begin{equation}\label{eq:energy-from-tangential}
\rho^{-\gamma}\int_{B_\rho}{|D_\tau u|}^p\dx\leq\rho^{-\gamma}\int_{B_\rho}{|Du|}^p\dx\leq cR^{-\gamma}\int_{B_{2R}\setminus B_R}{|D_\tau u|}^p\dx+c\biggl[\frac{|\mu|(B_{2R})}{\nu}\biggr]^{p'}, 
\end{equation}
thanks to \eqref{eq:holder-tangential} and H\"older's inequality. This proves \eqref{eq:energy-decay-tangential}, since for $R/4<\rho\leq R$ the estimate is trivial.
\end{proof}

\begin{proof}[Proof of Theorem~\ref{thm:main}]
By \eqref{eq:structure} we have  ${|D_\tau u|}^{p-1}\leq{|Du|}^{p-1}\leq|A(x,Du)|/\nu$ almost everywhere, and \eqref{eq:holder-tangential} implies \eqref{eq:main} with $c=c(n,p,L/\nu)$; the direct argument in the Appendix gives \eqref{eq:main} with $c=c(n,p)$. Finally, for $0<\rho\leq R/4$, \eqref{eq:energy-decay} follows from \eqref{eq:energy-from-tangential}, while for $R/4<\rho\leq R$ it is again trivial.
\end{proof}

\begin{proof}[Proof of Proposition \ref{prop:gradient-counterexample}]
We first construct a sequence of coefficients $b_k$ and corresponding solutions $w_k$ to
\begin{equation}\label{ak.Dwk}
-\operatorname{div}(b_k{|Dw_k|}^{p-2}Dw_k)=0 \qquad\text{in }B_1\equiv B_1(0), 
\end{equation}
with $w_k=x_1$ on $\partial B_1$. The coefficients $b_k(\,\cdot\,)$ will have common positive lower and upper bounds, while
\[
\sup_k\int_{B_1}{|Dw_k|}^p\dx<\infty\qquad\text{and}\qquad\int_{B_{1/2}}{|Dw_k|}^{p(1+\delta)}\dx\xrightarrow[k\to+\infty]{}\infty.
\]
In a second stage, in order to obtain a single solution, we adapt the gluing argument used by Faraco in the proof of \cite[Corollary~1.2]{Faraco} and place rescaled copies of the solutions $w_k$ in pairwise disjoint balls accumulating at the origin.

\medskip

\subsubsection*{Construction of the approximate solutions.}
For $t,s>0$, denote by $M(t,s)$ the $2\times n$ matrix with first row $te_1$ and second row $se_2$. 
Starting from $\delta_{M(1,1)}$, we construct a sequence of discrete probability measures by two successive rank-one splittings at each iteration. Given $\delta>0$, set $h:=1-2^{-p\delta/2}$ and define
\[
\lambda_1:=\frac{1-h}{2-h},\qquad \lambda_2:=\frac{1-h}{2^{p-1}-h},\qquad \theta:=\lambda_1\lambda_2.
\]
Since $(1-h)^2=2^{-p\delta}$, this choice gives
\begin{equation}\label{choice.h}
2^{p(1+\delta)}\theta=\frac{2^p}{(2-h)(2^{p-1}-h)}>1.
\end{equation}
Notice that the weights satisfy $(1-\lambda_1)h+2\lambda_1=1$ and $(1-\lambda_2)h+2^{p-1}\lambda_2=1$.

\subsubsection*{The iterative step} Suppose that the matrix $M(t,t^{p-1})$ carries mass $m$, that is, consider $m\delta_{M(t,t^{p-1})}$.

\medskip

\emph{Step 1)} Keeping the second row fixed, write $M(t,t^{p-1})$ as a convex combination of two matrices that differ only in the first row:
\[
M(t,t^{p-1})=(1-\lambda_1)M(ht,t^{p-1})+\lambda_1 M(2t,t^{p-1});
\]
accordingly, we split the Dirac mass as $m\,\delta_{M(t,t^{p-1})}\;\longmapsto\;(1-\lambda_1)m\,\delta_{M(ht,t^{p-1})}+\lambda_1 m\,\delta_{M(2t,t^{p-1})}$. The first Dirac is not modified again; the second is split further in the next Step 2.

\emph{Step 2)} Keeping the first row fixed, we split the second matrix obtained in {\em Step 1} as 
\[
M(2t,t^{p-1})=(1-\lambda_2)M(2t,ht^{p-1})+\lambda_2 M(2t,(2t)^{p-1}).
\]
We decompose the mass $\lambda_1m$ putting the weight $\lambda_1(1-\lambda_2)m$ at $M(2t,ht^{p-1})$ and the remaining mass $\lambda_1\lambda_2 m=\theta m$ to $M(2t,(2t)^{p-1})$: $\lambda_1 m\,\delta_{M(2t,t^{p-1})}\;\longmapsto\;\lambda_1(1-\lambda_2)m\,\delta_{M(2t,ht^{p-1})}+\lambda_1\lambda_2 m\,\delta_{M(2t,(2t)^{p-1})}$. Combining the two steps, one iteration of the process replaces the mass $m\,\delta_{M(t,t^{p-1})}$ by
\[
(1-\lambda_1)m\,\delta_{M(ht,t^{p-1})}+\lambda_1(1-\lambda_2)m\,\delta_{M(2t,ht^{p-1})}+\theta m\,\delta_{M(2t,(2t)^{p-1})}.
\]
This replacement has the following properties: 
\begin{itemize}
\item the total mass of the measure is preserved, since $(1-\lambda_1)+\lambda_1(1-\lambda_2)+\theta=1$;
\item the barycenter, which is the weighted sum of the matrices divided by their total mass, is preserved: both these quantities are preserved under convex combination of matrices. Since each of the two splittings we make is of this form, the three masses must have barycenter $M(t,t^{p-1})$;
\item in each of the two splittings (the first row in Step~1, the second row in Step~2) we replace a matrix by two matrices that differ in only one row, so their difference has rank one.
\end{itemize}

\subsubsection*{The iteration}
We start with mass $1$ at $M(1,1)$, $\delta_{M(1,1)}$, and apply the two steps above repeatedly, leaving the first two Dirac masses, with total mass $(1-\theta)m$, unchanged and iterating the construction only on the third atom, of mass $\theta m$ at $M(2t,(2t)^{p-1})$. At the $j$-th iteration, $j=0,\dots,k-1$, this matrix is $M(2^j,2^{j(p-1)})$ (that is, $t=2^j$) and it carries mass $\theta^j$, since each iteration multiplies the mass of the surviving matrix by $\theta$. After $k$ steps we obtain
\begin{equation}\label{nuk}
\Lambda_k:=\sum_{j=0}^{k-1}\theta^j\Big[(1-\lambda_1)\delta_{M(h2^j,\,2^{j(p-1)})}+\lambda_1(1-\lambda_2)\delta_{M(2^{j+1},\,h2^{j(p-1)})}\Big]+\theta^k\delta_{M(2^k,\,2^{k(p-1)})}, 
\end{equation}
with barycenter $M(1,1)$. Write $\Lambda_k=\sum_{i=1}^{2k+1}m_i\,\delta_{M_i}$, where $M_i=M(t_i,s_i)$ and $m_i>0$ is the mass of the atom $M_i$. At each step, the atoms at $M(ht,t^{p-1})$ and $M(2t,ht^{p-1})$ have ratios $s_i/t_i^{p-1}$ equal to $h^{1-p}$ and $2^{1-p}h$, respectively; the ratio is $1$ at the last atom $M(2^k,2^{k(p-1)})$. Thus, for every $i$,
\begin{equation}\label{bound.ratio}
\nu:=2^{1-p}h\leq\frac{s_i}{t_i^{p-1}}\leq h^{1-p}=:L
\end{equation}
and the ellipticity ratio $L/\nu=2^{p-1}h^{-p}$ is independent of $k$. Since the function $t\mapsto2^{-pt/2}-1$ is convex on $[0,1]$, we have $h=1-2^{-p\delta/2}\geq(1-2^{-p/2})\delta$, whence
\[
\frac L\nu\leq\frac{2^{p-1}}{(1-2^{-p/2})^p}\,\delta^{-p};
\]
moreover, $\lambda_1<1/2$ and $\lambda_2<2^{1-p}$; therefore, $\theta<2^{-p}$. Combining this with \eqref{choice.h} and the preceding bound yields
\[
0<-\log_2\theta-p<p\delta\leq c(p)(L/\nu)^{-1/p}, \qquad 0<\delta\leq1.
\]
The homogeneous solutions constructed below therefore show that the gain over $p$ in a uniform local higher integrability estimate for the gradient can be arbitrarily small as $L/\nu$ increases.

For any fixed $k\in\N$, enumerate the atoms as after \eqref{nuk}. Since $\Lambda_k$ is obtained from a Dirac mass by finitely many rank-one splittings, we may apply \cite[Proposition~2.3]{AFS}: for every sufficiently small $0<\varepsilon<\frac12\min_{i\ne j}|M_i-M_j|$, there exists a Lipschitz map $(v_\varepsilon,z_\varepsilon): B_{1/2}\to\mathbb R^2$ with $v_\varepsilon=x_1$ and $z_\varepsilon=x_2$ on $\partial B_{1/2}$ such that, using the notation 
\[
E_i^\varepsilon:=\{x\in B_{1/2}:|D(v_\varepsilon,z_\varepsilon)(x)-M_i|<\varepsilon\}=\{x\in B_{1/2}:D(v_\varepsilon,z_\varepsilon)(x)\in B_\varepsilon(M_i)\},
\]
where $B_\varepsilon(A)$ is the ball centered at the matrix $A$ with respect to the Euclidean norm $|\cdot|$ on $\mathbb R^{2\times n}$, these sets are pairwise disjoint, cover $B_{1/2}$ up to a set of measure zero, and satisfy
\[
 |E_i^\varepsilon|=m_i|B_{1/2}|\quad \text{for every $i=1,2,\dots,2k+1$}.
\]
The boundary condition allows us to extend $(v_\varepsilon,z_\varepsilon)$ to a Lipschitz map on $B_1$ by setting $v_\varepsilon=x_1$ and $z_\varepsilon=x_2$ on $B_1\setminus B_{1/2}$.

\subsubsection*{Passage to exact solutions.}
Using the affine extension $(v_\varepsilon,z_\varepsilon)(x)=(x_1,x_2)$ on $B_1\setminus B_{1/2}$, we consider the divergence-free field on $B_1$
\[
F_\varepsilon=(\partial_2z_\varepsilon,-\partial_1z_\varepsilon,0,\ldots,0).
\]
We also set $b_\varepsilon=s_i/t_i^{p-1}$ on each $E_i^\varepsilon$ and $b_\varepsilon=1$ elsewhere in $B_1$ and set $P_\varepsilon:=b_\varepsilon{|Dv_\varepsilon|}^{p-2}Dv_\varepsilon$.

\medskip

On the set $E_i^\varepsilon$, the two fields $P_\varepsilon$ and $F_\varepsilon$ are both close to $s_ie_1$:  for the second one, we directly have $|F_\varepsilon-s_i e_1|\leq |Dz_\varepsilon-s_i e_2|<\varepsilon$. For the first one, we use the local Lipschitz regularity of $\xi\mapsto b_\varepsilon{|\xi|}^{p-2}\xi$ near $t_i e_1\ne0$: since $b_\varepsilon t_i^{p-1}=s_i$ there and $|Dv_\varepsilon-t_i e_1|<\varepsilon$, it gives
\[
\bigl|b_\varepsilon{|Dv_\varepsilon|}^{p-2}Dv_\varepsilon - b_\varepsilon t_i^{p-1} {|e_1|}^{p-2}e_1\bigr|=|P_\varepsilon-s_i e_1|\leq c_k\varepsilon\qquad\text{a.e. on }E_i^\varepsilon,
\]
where $c_k$ is independent of $i$ and $\varepsilon$, since $k$ is fixed and there are only finitely many atoms. The triangle inequality now gives
\[
\bigl\|F_\varepsilon-P_\varepsilon\bigr\|_{L^{p'}(B_1)}\leq (c_k+1)\varepsilon {|B_{1/2}|}^{\frac1{p'}}\xrightarrow[\varepsilon\searrow0]{}0
\]
since both fields are equal to $e_1$ on $B_1\setminus B_{1/2}$. Let now $w_\varepsilon\in x_1+W^{1,p}_0(B_1)$ solve \[
-\operatorname{div}(b_\varepsilon{|Dw_\varepsilon|}^{p-2}Dw_\varepsilon)=0\qquad\text{in $B_1$};
\] 
it is quite easy to show that $Dw_\varepsilon-Dv_\varepsilon\to0$ in $L^p(B_1)$ by testing the weak formulation with $w_\varepsilon-v_\varepsilon\in W^{1,p}_0(B_1)$ and using that $F_\varepsilon$ is divergence free. For $p\geq2$, indeed, uniform monotonicity and H\"older's inequality show that $Dw_\varepsilon- Dv_\varepsilon\to 0$ in $L^p$ for each fixed $k$:
\[
\|Dw_\varepsilon-Dv_\varepsilon\|_{L^p(B_1)}^{p-1}\leq c(p,\delta)\|F_\varepsilon-P_\varepsilon\|_{L^{p'}(B_1)}\xrightarrow[\varepsilon\searrow0]{}0.
\]
For $1<p<2$, similarly, we start from 
\[
\|Dw_\varepsilon-Dv_\varepsilon\|_{L^p(B_1)}\leq \frac{c(p)}{\nu}{\Bigl[\|Dw_\varepsilon\|_{L^p(B_1)}+\|Dv_\varepsilon\|_{L^p(B_1)}\Bigr]}^{2-p}\|F_\varepsilon-P_\varepsilon\|_{L^{p'}(B_1)},
\]
which is a consequence of the weighted monotonicity inequality and H\"older's inequality, and we observe that for fixed $k$, the gradients $Dv_\varepsilon$ are uniformly bounded, since they are $\varepsilon$-close in norm to a finite set on $B_{1/2}$ and they are equal to $e_1$ outside $B_{1/2}$. The gradients $Dw_\varepsilon$ too are bounded in $L^p(B_1)$: comparing the energy of $w_\varepsilon$ with that of $x_1$ controls their norms uniformly in $\varepsilon$; thus also in this case we have the claimed convergence to zero of the difference of the gradients.  

Now consider the atom $M_i=M(2^k,2^{k(p-1)})$ in \eqref{nuk}: its mass is $m_i=\theta^k$, so $|E_i^\varepsilon|=\theta^k|B_{1/2}|$. Since $|Dv_\varepsilon-2^k e_1|<\varepsilon$ on $E_i^\varepsilon$, for $\varepsilon<2^{k-1}$ we obtain by set inclusion
\[
\bigl|\{x\in B_{1/2}:|Dv_\varepsilon(x)|>2^{k-1}\}\bigr|\geq \theta^k|B_{1/2}|.
\]
For each fixed $k$, the convergence of $Dw_\varepsilon-Dv_\varepsilon$ to zero in measure allows us to choose $0<\varepsilon_k<1/k$ such that
\[
\bigl|\{x\in B_{1/2}:|Dw_{\varepsilon_k}-Dv_{\varepsilon_k}|>2^{k-2}\}\bigr|\leq \frac12\theta^k|B_{1/2}|\ \implies\   \bigl|\{x\in B_{1/2}:|Dw_{\varepsilon_k}|>2^{k-2}\}\bigr|\geq \frac12\theta^k|B_{1/2}|.
\]
Relabeling $w_k:=w_{\varepsilon_k}$ and $b_k:=b_{\varepsilon_k}$ defines the functions sought in \eqref{ak.Dwk}; indeed, recalling that $2^{p(1+\delta)}\theta>1$ by \eqref{choice.h}, the preceding super-level estimate gives
\[
\int_{B_{1/2}}{|Dw_k|}^{p(1+\delta)}\dx\geq 2^{(k-2)p(1+\delta)}\bigl|\{x\in B_{1/2}:|Dw_k(x)|>2^{k-2}\}\bigr|\geq \frac{c(n)}{4^{p(1+\delta)}}(2^{p(1+\delta)}\theta)^k\xrightarrow[k\to+\infty]{}+\infty.
\]
On the other hand, $w_k$ minimizes the weighted $p$-energy with boundary values $x_1$, and using $x_1$ as a competitor and recalling the bound in \eqref{bound.ratio}, we have
\begin{equation}\label{uniform.bound}
\int_{B_1}{|Dw_k|}^p\dx\leq c(n,p,\delta). 
\end{equation}

\subsubsection*{Construction of a single solution.}
Extend $w_k$ by $x_1$ and $b_k$ by $1$ outside $B_1$. By the maximum principle, $|w_k|\leq1$ in $B_1$; moreover, $w_k$ is $p$-harmonic in $B_1\setminus\overline B_{1/2}$ and equals $x_1$ on $\partial B_1$. The boundary estimate in \cite[Theorem~1.2]{Antonini}, together with the uniform $p$-energy bound above, therefore gives
\[
\sup_{\partial B_1}|Dw_k|\leq c(n,p,\delta).
\]
The field $b_k{|Dw_k|}^{p-2}Dw_k$ is divergence free on either side of $\partial B_1$, so its negative divergence is the signed measure
\begin{equation}\label{measure.boundary}
\bigl\langle{|Dw_k|}^{p-2}Dw_k-e_1, \boldsymbol{n}\bigr\rangle\,\mathcal H^{n-1}\!\mathbin{\llcorner} {\partial B_1}, 
\end{equation}
where $\boldsymbol{n}$ is the outer unit normal and, with a slight abuse of notation, we denote by $Dw_k$ the interior trace of the gradient on $\partial B_1$.

\medskip

Finally, we choose $x_j=2^{-j}e_1$ and $r_j=2^{-j-2}$ for $j\geq1$: with this choice, the balls $B_{r_j}(x_j)$ are pairwise disjoint, lie in $B_1$, and accumulate at the origin. Moreover, we choose $k_j$ large enough so that
\[
r_j^n\int_{B_{1/2}}{|Dw_{k_j}|}^{p(1+\delta)}\dx\geq1.
\]
Setting $\varphi_k(y)=w_k(y)-y_1$ for $y\in\mathbb R^n$, we trivially have $\varphi_k\in W^{1,p}(\mathbb R^n)$ and $\varphi_k=0$ outside $B_1$. For $x\in B_1$, we define
\[
u(x)=x_1+\sum_{j=1}^\infty r_j\varphi_{k_j}\Bigl(\frac{x-x_j}{r_j}\Bigr),\qquad a(x)=1+\sum_{j=1}^\infty\biggl[b_{k_j}\Bigl(\frac{x-x_j}{r_j}\Bigr)-1\biggr]:
\]
since $\varphi_k=0$ and $b_k=1$ outside $B_1$, and the balls $B_{r_j}(x_j)$ are pairwise disjoint, each sum has at most one nonzero term at any given point $x$. We also call $u_m, a_m$ the partial sums of the series defining $u$ and $a$: $u_m-x_1\in W^{1,p}_0(B_1)$ and, for $\ell>m$, \eqref{uniform.bound} gives
\[
\int_{B_1}{|Du_\ell-Du_m|}^p\dx=\sum_{j=m+1}^{\ell}r_j^n\int_{B_1}{|Dw_{k_j}-e_1|}^p\dx\leq c(n,p,\delta)\sum_{j=m+1}^\infty r_j^n\xrightarrow[m\to+\infty]{}0.
\]
Thus, by Poincar\'e's inequality, $u_m$ converges in $W^{1,p}(B_1)$ to its pointwise limit $u$ and for each $B_{r_j}(x_j)$,
\[
Du(x)=Dw_{k_j}\Bigl(\frac{x-x_j}{r_j}\Bigr)\qquad\text{for almost every }x\in B_{r_j}(x_j).
\]
Let $\sigma_k$ denote the measure in \eqref{measure.boundary} and set $\mu_j:=r_j^{n-1}(T_j)_\#\sigma_{k_j}$, where $T_j(y)=x_j+r_jy$. Then
\[
|\mu_j|(\partial B_{r_j}(x_j))=r_j^{n-1}\int_{\partial B_1}\bigl|\langle {|Dw_{k_j}(y)|}^{p-2}Dw_{k_j}(y)-e_1,y\rangle\bigr|\,d\mathcal H^{n-1}(y)\leq c(n,p,\delta)r_j^{n-1},
\]
whence the series $\mu=\sum_j\mu_j$ converges in total variation. Since $Du_m\to Du$ in $L^p(B_1)$, $a_m\to a$ almost everywhere and $a_m\leq L$, the fluxes $a_m{|Du_m|}^{p-2}Du_m$ converge to $a{|Du|}^{p-2}Du$ in $L^{p'}(B_1)$. Passing to the limit in $-\operatorname{div}(a_m{|Du_m|}^{p-2}Du_m)=\sum_{j=1}^m\mu_j$ gives \eqref{eq:counterexample}. For $p>n$, Theorem~\ref{thm:main} ensures that $u\in C^{0,\gamma}_{\mathrm{loc}}(B_1)$, whereas the choice of $k_j$ gives
\[
\int_{B_{r_j/2}(x_j)}{|Du|}^{p(1+\delta)}\dx=r_j^n\int_{B_{1/2}}{|Dw_{k_j}|}^{p(1+\delta)}\dx\geq1.
\]
If we fix an arbitrary $r\in(0,1)$, then for $j$ sufficiently large we have $B_{r_j/2}(x_j)\subset B_r(0)$ and summing over these disjoint balls gives \eqref{eq:counterexample.energy}.
\end{proof}
We conclude with the proof of Remark \ref{rem:Linfty}: with $B_j=B_{r_j}(x_j)$ being the balls used in the construction and $g_j$ the density of the measure concentrated on $\partial B_j$, as in \eqref{measure.boundary}, write
\[
\mu=\sum_j g_j\,\mathcal H^{n-1}\mathbin{\llcorner}\partial B_j,\qquad \sup_j\|g_j\|_{L^\infty(\partial B_j)}<\infty.
\]
The field $a{|Du|}^{p-2}Du-e_1$ is divergence free in $B_j$, and its interior normal trace on $\partial B_j$ is $g_j$, whence $\int_{\partial B_j}g_j\,d\mathcal H^{n-1}=0$. For every $\varphi\in C_c^\infty(B_1(0))$, if we denote by $(\varphi)_{B_j}$ its average over $B_j$, we thus have
\[
\int_{\partial B_j}\varphi g_j\,d\mathcal H^{n-1}=\int_{\partial B_j}\bigl(\varphi-(\varphi)_{B_j}\bigr)g_j\,d\mathcal H^{n-1}.
\]
Since the $g_j$ are uniformly bounded and the balls $B_j$ are pairwise disjoint, the trace inequality on each ball $B_j$ and Poincar\'e's inequality yield
\[
\left|\int_{B_1}\varphi\,d\mu\right|=\biggl|\sum_j\int_{\partial B_j}\bigl(\varphi-(\varphi)_{B_j}\bigr)g_j\,d\mathcal H^{n-1}\biggr|\leq c\sum_j\int_{B_j}|D\varphi|\dx\leq c\int_{B_1}|D\varphi|\dx.
\]
We have shown that $D\varphi\mapsto-\int_{B_1}\varphi\,d\mu$ is a bounded linear functional on the subspace of $L^1(B_1;\mathbb R^n)$ formed by gradients of test functions; by the Hahn-Banach theorem, it extends to all of $L^1(B_1;\mathbb R^n)$ and by duality there exists $G\in L^\infty(B_1;\mathbb R^n)$ such that $\operatorname{div}G=\mu$ in $B_1$.

\appendix
\section{An alternative proof}
We here report an alternative proof of the H\"older estimate of Theorem~\ref{thm:main}, whose origin is described in the AI declaration below. The proof is shorter than the one in Paragraphs~\ref{sec:homogeneous} and~\ref{sec:comparison} and provides estimate \eqref{eq:main} with a constant only depending on $n$ and $p$, but it does not separate the tangential contribution of the gradient; it is similar to the proof for weak subsolutions in \cite[Proposition~5.1]{HastoOk}, which the author became aware of only after obtaining it.

\medskip

\begin{proof}[An alternative proof of \eqref{eq:main}]
 Fix $x,y\in B_{R/2}(x_0)$, take $T_{h,k}$ as in \eqref{Thk} with levels $h,k$ as in \eqref{levels.hk} with $u$ in place of $v$ (but still with $k>0$ without loss of generality) and $\eta$ a radial cutoff function as in the proof of Lemma \ref{lem:strip} for $\varrho=R$, $\sigma=2R$. Testing \eqref{eq:weak} with $T_{h,k}(u)\eta$ gives
\[
\nu\int_{B_R(x_0)}{|D(T_{h,k}(u))|}^p\dx\leq k\biggl[\frac1R\int_{B_{2R}(x_0)\setminus B_R(x_0)}|A(x,Du)|\dx+|\mu|(B_{2R}(x_0))\biggr];
\]
since $|T_{h,k}(u(x))-T_{h,k}(u(y))|=k$, Morrey's inequality on $B_R(x_0)$ yields
\[
k^p\leq c(n,p){|x-y|}^{p-n}\int_{B_R(x_0)}{|D(T_{h,k}(u))|}^p\dx.
\]
Combining the two estimates and dividing by $k$ gives \eqref{eq:main}.
\end{proof}

\bigskip

\noindent\textbf{AI Declaration.} 
The author used ChatGPT (OpenAI) and Claude (Anthropic) for language editing, literature searches, and \LaTeX{} formatting. In addition, the author acknowledges the direct contribution of ChatGPT Astra 6 \& 6.2 to the proofs of Lemma~\ref{lem:monotone-field} (which removes the necessity of the strong monotonicity assumption \eqref{eq:p-monotonicity} for the main result), Remark \ref{rem:optimal} and Proposition~\ref{prop:gradient-counterexample}; for the latter, they found the construction given in the proof, following the author's suggestion to argue by analogy with earlier constructions in the literature, in particular \cite{AFS,Faraco}. Finally, when tested by the author on the day of its release to assess its performance, Astra~6 produced the short proof given in the Appendix, which we reproduced with the sole change of adapting the notation to that of the present paper.

The author developed the remaining mathematical arguments and results: he independently verified all the arguments in the article and takes sole responsibility for its content and any remaining errors.

\medskip

{\bf Acknowledgments}. The author is supported by the European Research Council through the ERC Starting Grant project NEW, no.~101220121.

\end{document}